\documentclass[pdflatex,sn-mathphys-num]{sn-jnl}

\usepackage{graphicx}
\usepackage{multirow}
\usepackage{amsmath,amssymb,amsfonts}
\usepackage{amsthm}
\usepackage{mathrsfs}
\usepackage[title]{appendix}
\usepackage{xcolor}
\usepackage{textcomp}
\usepackage{manyfoot}
\usepackage{booktabs}
\usepackage{algorithm}
\usepackage{algorithmicx}
\usepackage{algpseudocode}
\usepackage{listings}
\usepackage[T1]{fontenc}
\usepackage{cleveref}
\usepackage{tikz}
\usepackage{subcaption}
\usepackage{dsfont}
\usepackage{circledsteps}
\usepackage{mathtools}
\usepackage{float}

\theoremstyle{thmstyleone}
\newtheorem{theorem}{Theorem}%  meant for continuous numbers
\newtheorem{proposition}{Proposition} 
\newtheorem{lemma}{Lemma} 

\theoremstyle{thmstyletwo}

\newtheorem{remark}{Remark}

\theoremstyle{thmstylethree}

\begin{document}

\title[First Return Time of the LERRW]{On the First Return Time of the Linearly Edge Reinforced Random Walk}

\author[1]{\fnm{Riddhipratim} \sur{Basu}}\email{rbasu@icts.res.in}

\author[1]{\fnm{Abhishek} \sur{Dhar}}\email{abhishek.dhar@icts.res.in}

\author[2]{\fnm{Gady} \sur{Kozma}}\email{gady.kozma@weizmann.ac.il}

\author[1]{\fnm{Priyadharshini} \sur{Velusamy}}\email{priyadharshini.v@icts.res.in}

\affil[1]{\orgname{International Centre for Theoretical Sciences}, \city{Bengaluru}, \country{India}}

\affil[2]{\orgname{The Weizmann Institute of Science}, \orgaddress{\city{Rehovot}, \country{Israel}}}

\abstract{
For the linearly edge reinforced random walk on $\mathbb{Z}^d$, we study the tail of the first return time distribution. We show that on $\mathbb{Z}$, the probability of no return to the starting point by time $n$ decays as $\Theta (n^{-1/2})$, with the exponent independent of the initial edge weight $a>0$. It is well known that the linearly edge reinforced random walk can be represented as an annealed random walk in a random environment; our proof is based on a large-deviation analysis of the independent random environment for $\mathbb Z$. We also show that on $\mathbb{Z}^d, d \ge 2$, the probability of no return by time $n$ is upper bounded by $n^{-1/2 + o(1)}$ at small $a$.
}

\keywords{linearly edge reinforced random walk, reinforced random walks, random walks in random environments, first-return time, return-time asymptotics}

\maketitle

\section{Introduction}\label{s:introduction-and-motivation} 
The study of self-interacting processes is an active and interesting area of research. Such processes include, for example, the self-avoiding walk \cite{MadrasSlade_SelfAvoidingWalk_1996}, urn processes \cite{Pemantle_SurveyRandomProcesses_2007,Mahmoud_PolyaUrnModels_2008} and preferential attachment models \cite{BarabasiAlbert_EmergenceScalingRandom_1999}. A particularly important class consists of random walks with memory, where the walker takes the next step according to a probability distribution which depends on the past history. These can be used to model several biological and physical phenomena, including animal movement and foraging \cite{BoyerSolis-Salas_RandomWalksPreferential_2014}, and collective trail formation \cite{GossEtAl_SelforganizedShortcutsArgentine_1989,StevensOthmer_AggregationBlowupCollapse_1997}. Examples include the elephant random walk \cite{SchutzTrimper_ElephantsCanAlways_2004,BaurBertoin_ElephantRandomWalks_2016}, random walks with preferential relocations \cite{BoyerSolis-Salas_RandomWalksPreferential_2014,MaillerBravo_RandomWalksPreferential_2019}, persistent random walks \cite{Goldstein_DIFFUSIONDISCONTINUOUSMOVEMENTS_1951,Kac_StochasticModelRelated_1974} among others. The non-Markovian nature of these walks makes their analysis challenging in general.

One of the most well-studied classes of such models is \textit{reinforced random walks}, where each time the random walk crosses an edge, or visits a vertex, the weight of the edge / the vertex is (positively) reinforced according to a prescribed rule and the probability of the walk crossing the edge or visiting the vertex increases accordingly. These walks come in two main variations, namely, edge reinforced random walks (ERRW) and vertex reinforced random walks (VRRW), which behave in dramatically different ways. Within the ERRW, there are many variations depending on the nature of the reinforcement. The most popular ones are the linearly edge reinforced random walk (LERRW) where the edge weight increases linearly in the number of traversals, and the once reinforced random walk (ORRW) where the reinforcement only occurs the first time a new edge is traversed \cite{Pemantle_SurveyRandomProcesses_2007,Kozma_ReinforcedRandomWalk_2013, Collevecchio_Tarres, ElboimKozma_OncereinforcedRandomWalk_2026, Collevecchio_Tarres26}. 

Our object of study in this paper is the LERRW, so next we define the model. For any locally finite graph $G$ and each edge $e\in G$, we set the initial weight to be $a>0$. This parameter controls the strength of the reinforcement. We define the edge weight at time $n$ as $W_n(e):= a + \#\{\text{the edge}~e~\text{was traversed up to time}~n\}$. Now denoting the reinforced random walk by $\{X_{n}:n\ge 0\}$, given $X_n=x$, $X_{n+1}$ is obtained by crossing an edge $e$ adjacent to $x$ with probability proportional to $W_n(e)$. Observe that small $a$ corresponds to strong reinforcement whereas large $a$ corresponds to weak reinforcement, and the case $a=\infty$ formally corresponds to the simple random walk on $G$. The model was introduced by Diaconis in the 1980s and is one of the most well studied models of reinforced random walk. The reason LERRW is rather well understood is the property of \textit{partial exchangeability}, which states that the probability of any finite trajectory is a function only of the number of times the trajectory traverses each edge and not of the order in which the traversals occur. If the LERRW is recurrent on $G$, then partial exchangeability implies that it can be obtained as a mixture of reversible Markov chains \cite{DiaconisFreedman_FinettisTheoremMarkov_1980,Rolles_HowEdgereinforcedRandom_2003}, or in other words, a random walk in a random environment (RWRE) that is reversible. That is, there exists a collection of random conductances on the edges of $G$ (whose joint law depends on $a$ as well as the starting vertex of the LERRW), such that the random walk on this random conductance network, once annealed, gives the same law as the LERRW on $G$. Coppersmith-Diaconis obtained a formula for the joint distribution of the random conductances on a general finite graph in an unpublished work \cite{CoppersmithDiaconis_RandomWalkReinforcement_1986}. A proof of this \textit{magic formula} was subsequently given in \cite{KeaneRolles_EdgereinforcedRandomWalk_2000}, and later also by 
\cite{MerklEtAl_MagicFormulaLinearly_2008}, for a more general case involving arbitrary initial edge weights. The existence of a mixture representation  was shown for any locally finite graph in \cite{MerklRolles_RandomEnvironmentLinearly_2007}.

In the case when $G=\mathbb{Z}$ (our primary focus in this paper), the RWRE correspondence becomes more explicit, and there exists a collection of independent random variables $\omega_x$---whose joint law will be denoted by $P$ (in fact, $\omega_x$ are i.i.d.\ on the positive and the negative half-lines, with $\omega_1$ equal in distribution to $1-\omega_{-1}$, explicit formulae recalled in the next section)---such that the law of the LERRW on $\mathbb{Z}$ coincides with the mixture of birth-death chains where probabilities of birth and death at location $x$ equal $\omega_x$ and $1-\omega_x$ respectively. As already mentioned, the LERRW is equivalent to random walk in random environment on every graph, but on trees this environment is independent. Using this, and Solomon's criterion for recurrence of random walk in random environment, recurrence of LERRW on $\mathbb{Z}$ was established for all $a$ in \cite{Pemantle_PhaseTransitionReinforced_1988}. A phase transition from recurrence to transience was established for binary trees \cite{Pemantle_PhaseTransitionReinforced_1988} and later for infinite locally finite trees with branching number greater than one in \cite{LyonsPemantle_RandomWalkRandom_1992,Michel_LinearlyEdgeReinforcedRandom_2023}, using the random walk in independent random environment representation and large-deviation estimates. When the graph has cycles, the independence is lost and the problem becomes much more difficult. A major development in the early 2010s established a connection to the vertex reinforced jump process (VRJP) (LERRW is a mixture of time changed VRJP with independent gamma conductances) and the supersymmetric hyperbolic sigma model, and proved recurrence for small $a$ on any graph of bounded degree \cite{SabotTarres_EdgereinforcedRandomWalk_2015}. This also provided a re-derivation of the Coppersmith-Diaconis magic formula using the language of supersymmetry. An independent proof of localization for small $a$ on bounded degree graphs (which does not use the magic formula) was also established in \cite{AngelEtAl_LocalizationLinearlyEdge_2014}. Transience for large $a$ in $\mathbb Z^d, d \ge 3$ was also shown using the VRJP representation and the supersymmetric hyperbolic sigma model, which settled the question of recurrence and transience for $d \ge 3$ \cite{ DisertoriEtAl_TransienceEdgeReinforcedRandom_2015}. An account of the connections between the LERRW, the VRJP and the supersymmetric hyperbolic sigma model can also be found in the survey \cite{Kozma_ReinforcedRandomWalk_2013}. Recurrence in $\mathbb Z^2$ for any $a > 0$ was later shown using the random Schr\"odinger operator representation \cite{SabotZeng_RandomSchrodingerOperator_2018}. In recent years, there has been further progress in understanding the nature of the recurrence-transience transition \cite{BauerschmidtEtAl_DynkinIsomorphismMermin_2019, CollevecchioZeng_NoteRecurrenceVertex_2021, Poudevigne-Auboiron_MonotonicityPhaseTransition_2022, SabotZeng_RandomSchrodingerOperator_2018, Wang_Zeng}.

\begin{figure}[t]
    \centering
    \begin{subfigure}[t]{0.49\textwidth}
        \centering
        \includegraphics[width=\textwidth]{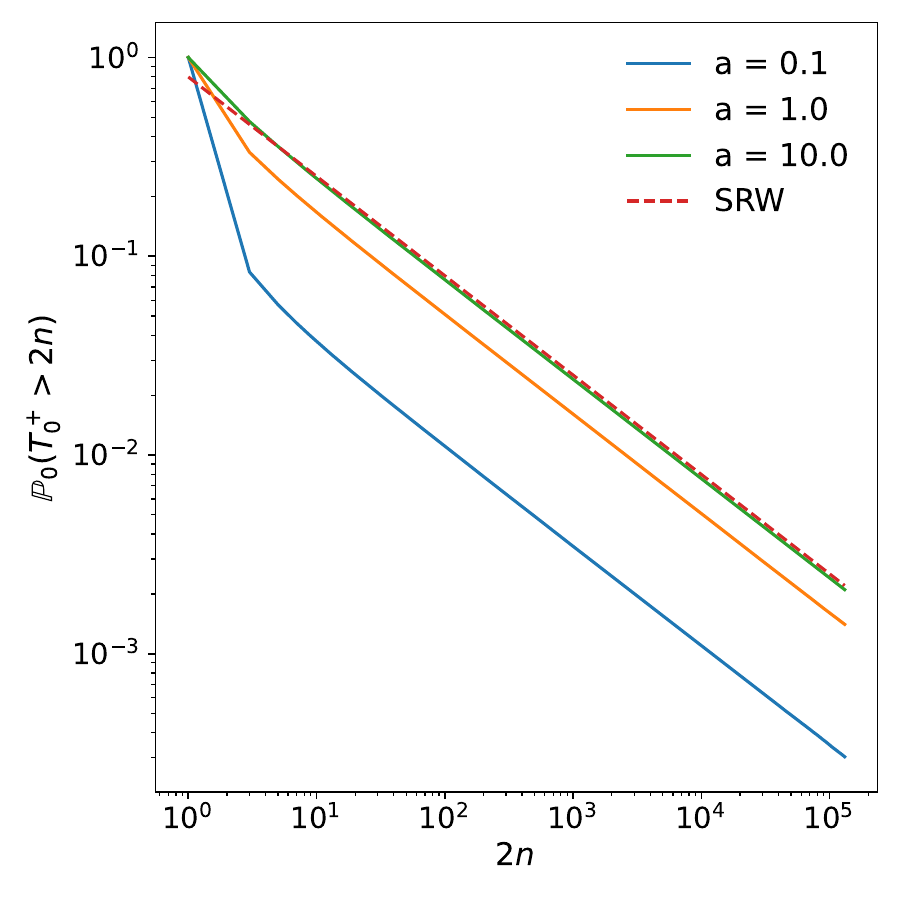}
    \caption{$\mathbb{P}_0(T_0^+>2n)$}
\label{fig:first-return-tail}
    \end{subfigure}
    \hfill
    \begin{subfigure}[t]{0.49\textwidth}
        \centering
        \includegraphics[width=\textwidth]{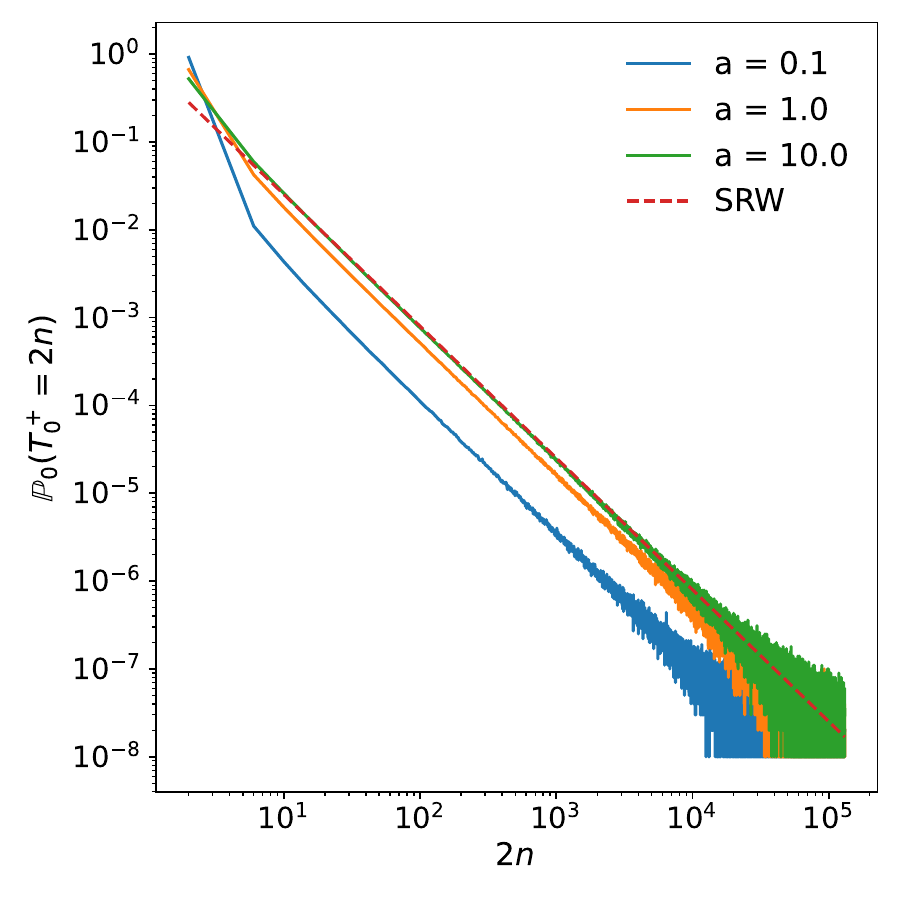}
    \caption{$\mathbb{P}_0(T_0^+=2n)$}
    \label{fig:first-return-distribution}
    \end{subfigure}
    \caption{First-return statistics for the LERRW on $\mathbb Z$ with $a = 0.1, 1.0, 10.0$ shown on a log-log scale, estimated from $10^8$ independent trajectories simulated up to $2^{17}$ time steps. Dashed lines show the corresponding statistics for the simple random walk (SRW) on $\mathbb Z$. Panels (a) and (b) indicate that the first-return tail probability (or the survival function) and the first-return probability for the LERRW have the same power-law exponents as those for the SRW, namely $1/2$ and $3/2$ respectively.}
    \label{fig:both}
\end{figure}

By now, the one-dimensional LERRW is considered to be very well understood. It is known that for each $a$ the environment decays exponentially and thus it is a mixture of positive recurrent birth-death chains and the stationary measure of these chains has a positive exponential decay rate. Moreover, the annealed chain itself is exponentially localized \cite{MerklRolles_EdgereinforcedRandomWalk_2009}. We address a question which, however, does not seem to have been considered in the literature so far. For the LERRW on $\mathbb{Z}$ starting from $0$, we consider $T_0^+$, the first return time to $0$. It was already shown in \cite{Pemantle_PhaseTransitionReinforced_1988} that $\mathbb{E}_0[T_0^+]=\infty$. We establish the following result, first revealed to us in simulations (see \Cref{fig:first-return-tail}),  that the tail of $T_0^+$ decays as $\Theta(n^{-1/2})$, with the exponent \textit{independent of $a$}. Note that $n^{-1/2}$ is also the rate of tail decay of the return time probability for the simple random walk (SRW) on $\mathbb{Z}$ (the case $a=\infty$). Our simulations also show that the first-return probability decays as $n^{-3/2}$, as in the case of the SRW (\Cref{fig:first-return-distribution}), although this is not immediate from our result in its current form.

\begin{theorem}
    \label{t:main}
    For the linearly edge reinforced random walk on $\mathbb{Z}$ with reinforcement parameter $a>0$, there exists a constant $C=C(a)>1$ such that for all $n\ge 1$
    \begin{equation*}
        C^{-1} n^{-1/2}\le \mathbb{P}_0(T_0^+\ge n) \le C n^{-1/2}  .
    \end{equation*}
\end{theorem}

Although the first-return-tail decay rates for the LERRW and the SRW on $\mathbb{Z}$ agree (up to constant prefactors), the mechanism by which the LERRW attains a large first return time is completely different from that of the SRW. 
As one would expect, our proof also exploits the RWRE representation of LERRW. As mentioned above, for a typical realization of the random environment the return time has fast-decaying tails. Therefore, roughly speaking, one could get a large first return time in two ways, one is the environment itself being atypical, and the second is the random walk behaving in an atypical way. For the lower bound, we show that there exists a class of environments with probability of order $n^{-1/2}$ on which the typical return time is $\Theta_P(n)$. The upper bound follows from showing that all other ways of achieving $T_0^+\ge n$ have a total probability contribution of order at most $n^{-1/2}$. 

Our proof involves the explicit formula for the stationary measure of a birth-death chain and a calculation involving the random walk with i.i.d.\ increments $\log(\frac{\omega_x}{1-\omega_x})$. A priori, the tail exponent being independent of $a$ might be surprising, but it is a consequence of the fact that, \textit{for every $a>0$}, $\frac{1}{2}$ is the common exponent for which the i.i.d.\ random variables 
$\{\omega_{x}:x>0\}$ satisfy 
\begin{equation}
    \label{e:ward}
    E_P\left[ \biggl( \frac{\omega_x}{1-\omega_x}\biggr)^{1/2}\right]=1.
\end{equation}
See \Cref{l:ward} for a proof. Note that this is the same as the Lundberg exponent for the random walk with increments  $\log(\frac{\omega_x}{1-\omega_x})$ (this random walk has a negative drift in our case) being equal to $\frac{1}{2}$. The work \cite{KestenEtAl_LimitLawRandom_1975} by Kesten--Kozlov--Spitzer is closely related to our problem; it considers a random walk in random environment on $\mathbb{Z}$ where the walker at $x$ jumps to the right with probability $\alpha_x$ for some i.i.d.\ random variables $\alpha_x$ satisfying 
\[
E_P\left[\left(\frac{1-\alpha_x}{\alpha_x}\right)^{\kappa}\right] 
=
1,
\]
for some $\kappa\in (0,2)$. Since the environment is i.i.d.\ on $\mathbb{Z}$, under some further assumptions, the annealed walk there is transient and \cite{KestenEtAl_LimitLawRandom_1975} determines the limit law. Power law tails with exponent $\kappa$ appear for various statistics in \cite{KestenEtAl_LimitLawRandom_1975}. In our set-up, however, the random environment on average has a bias towards the origin from both left and right and the walk is hence recurrent. It does not appear that \Cref{t:main} follows directly from the results of \cite{KestenEtAl_LimitLawRandom_1975}. Our upper bound, nonetheless, follows rather easily from an estimate in \cite{Kesten_RandomDifferenceEquations_1973} (see \Cref{l:partition-function-tail-bound}), which was also the starting point of the analysis in \cite{KestenEtAl_LimitLawRandom_1975}.

Our proof of Theorem \ref{t:main} is one-dimensional but a weaker form of the upper bound can be carried out more generally. The key is the identity 
$E_P\left[\sqrt{\frac{\pi^{\omega}(x)}{\pi^{\omega}(0)}}\right]=1$ where $\pi^{\omega}(\cdot)$ denotes the stationary measure of the random walk in a fixed environment $\omega$ (see \Cref{l:ward}). This identity in fact holds more generally (see \Cref{l:merkl-rolles}). Using this, for LERRW on $\mathbb{Z}^d$, we prove the following upper bound with the same exponent and logarithmic corrections in the small $a$ regime, where exponential decay of the stationary measure for the RWRE is known \cite[Theorem~1 and Theorem~2]{AngelEtAl_LocalizationLinearlyEdge_2014}. 

For the following theorem, as in the one-dimensional case, let $T_0^+$ denote the time of the first return and $\mathbb{P}_0$ denote the law of LERRW started from the origin on $\mathbb Z^d, d\ge 2$.

\begin{theorem}
    \label{t:hd}
    For $d\ge 2$, there exists $a_0=a_0(d)$ such that for all $a<a_0$ there exists $C=C(a)>0$ such that for all $n\ge 2$ we have 
    $$\mathbb{P}_0(T_0^+\ge n)\le C(\log n)^{3d/2}n^{-1/2}.$$
\end{theorem}

\section{Preliminaries and an Overview of the Argument}
The objective of this section is to introduce the necessary objects from the theory of LERRW on $\mathbb{Z}$ and provide a proof of the upper and lower bounds in \Cref{t:main} modulo a few technical lemmas. Let us start with the precise definition of the model. 

The linearly edge reinforced random walk on $\mathbb Z$ starts with a constant initial weight $a>0$ on the edges of the nearest neighbour graph of $\mathbb{Z}$. The law of the LERRW started at $0$ will be denoted by $\mathbb{P}$ (as usual, the law of LERRW started at $x\in \mathbb{Z}$ will be denoted by $\mathbb{P}_x$; $\mathbb{P}, \mathbb{P}_x$ depend on $a$, but we shall suppress this dependence in the notation). Let $X_n$ be the position of the walk at time $n$. The probability of its position at time $n+1$ is,
\begin{equation*}
    \mathbb{P}(X_{n+1}=x\pm1 \mid X_0, X_1, \ldots, X_n=x) 
    = 
    \frac{W_n({\{x,x\pm1\}})}{W_n({\{x,x-1\}})+W_n({\{x,x+1\}})},
\end{equation*}
where $W_n(\cdot)$ is the edge weight process defined by,
\begin{align*}
    W_{n+1}(\{x,y\}) 
    = 
    W_n({\{x, y\}}) + \mathbf{1}_{\{\{X_{n}, X_{n + 1}\} = \{x, y\}\}}, 
\end{align*}
for all edges $\{x,y\}$, with $W_0 \equiv a$. 

\subsection{LERRW as a Random Walk in a Random Environment}

We now describe how the LERRW on $\mathbb Z$ can be represented as a mixture of random walks (i.e., a random walk in an (independent) random environment). Let $(\omega_{x})_{x\in \mathbb{Z}} \in [0,1]^{\mathbb{Z}}$ denote a collection of independent random variables with the distributions 

\begin{equation}
\label{e:mu}
    \omega_x
    \sim
    \begin{cases}
        \operatorname{Beta}\left(\frac{a}{2},\frac{a+1}{2}\right)\quad
        &\text{ if } x > 0,\\
        \operatorname{Beta}\left(\frac{a}{2},\frac{a}{2}\right) 
        &\text{ if } x = 0,\\
        \operatorname{Beta}\left(\frac{a+1}{2},\frac{a}{2}\right) 
        &\text{ if } x < 0.
    \end{cases}
\end{equation}
The distribution of $\omega$ is denoted by $P$. We denote by $E_P[\cdot]$, the expectation with respect to the law $P$. As before, $P$ depends on $a$, but to reduce notational overhead we shall suppress this dependence. 

For a fixed $\omega \in [0,1]^{\mathbb{Z}}$, let $X^{\omega}_n$ denote a birth-death chain on $\mathbb{Z}$ in the environment $\omega$ with law $P^{\omega}$ (for $x\in \mathbb{Z}$, the law of this chain started at $x$ will be denoted by $P^{\omega}_x$), i.e., for all $x\in \mathbb{Z}$

\begin{equation*}
    P^{\omega}_x(X^{\omega}_{1} = x + i) 
    = 
    \begin{cases}
        \omega_x        & \text{ if } i = +1,\\
        1 - \omega_x    & \text{ if } i = -1,\\
        0               & \text{ if } i \notin \{-1, +1\}.
    \end{cases}
\end{equation*}

The following fundamental lemma gives the representation of LERRW as the annealed random walk $X^{\omega}_{n}$ when $\omega\sim P$. 

\begin{lemma}[\citeauthor{Pemantle_PhaseTransitionReinforced_1988}, \citeyear{Pemantle_PhaseTransitionReinforced_1988}, Lemma~1 and Lemma~2]
\label{l:LERRW-RWRE-equivalence}

The LERRW on $\mathbb Z$ with initial edge weight $a > 0$, and started at $0$, is equal in law to the annealed random walk  started at $0$, in the random environment $\omega = (\omega_x)_{x\in\mathbb Z}$ defined in \eqref{e:mu}. That is, 
\begin{equation*}
    \mathbb{P}_0(X_1 = x_1, \ldots, X_n = x_n) 
    =
    E_P[P^{\omega}_0(X_1^{\omega} = x_1, \ldots, X^{\omega}_n = x_n)].
\end{equation*}
\end{lemma}

\subsection{Properties of the birth-death chains }
\subsubsection*{Stationary measure}
From the general theory of birth-death chains, one can show that for $P$-a.e. $\omega$, the chain $P^{\omega}$ is positive recurrent and explicitly write down the stationary distribution. Define the partition function
\begin{equation}
\label{e:zdef}
    Z^{\omega} 
    := 
    1
    +
    \sum_{x<0}\frac{1 - \omega_{0}}{\omega_{x}} \prod_{i=x+1}^{-1}\frac{1 - \omega_{i}}{\omega_{i}} 
    + 
    \sum_{x>0}\frac{\omega_{0}}{1-\omega_x}\prod_{i=1}^{x-1}\frac{\omega_{i}}{1-\omega_{i}}.
\end{equation} 
It is well known (see e.g.\ \cite{Solomon_RandomWalksRandom_1975, Michel_LinearlyEdgeReinforcedRandom_2023}) that 
    $Z^{\omega}<\infty$
$P$-almost surely. Indeed, since $\frac{\omega_i}{1-\omega_i}$ are i.i.d.\ for $i>0$ and 
\begin{equation}
\label{e:mean-log-bias}
    E_P\left[\log \frac{\omega_1}{1 - \omega_1}\right]
    = 
    \psi\left(\frac{a }{2}\right) - \psi\left(\frac{a+1}{2}\right) < 0
\end{equation}
where $\psi(z)=\frac{d}{dz}\log \Gamma(z)$ is the digamma function, it follows from the strong law of large numbers that the terms in the above sum decay exponentially in $x$ almost surely as $x\to \infty$ and a similar calculation gives the same conclusion for the terms for large negative $x$, which together gives the desired conclusion. Therefore for almost every $\omega$, the birth-death chain $X_n^{\omega}$ is positive recurrent and its stationary measure is given by 

\begin{equation}
    \pi^{\omega}(x) = 
    \begin{cases}
        \dfrac{1}{Z^{\omega}}\cdot \frac{1 - \omega_{0}}{\omega_{x}} \prod_{i=x+1}^{-1}\frac{1 - \omega_{i}}{\omega_{i}} &\text{ if $x < 0$},\\
        \dfrac{1}{Z^{\omega}}  &\text{ if $x = 0$},\\
        \dfrac{1}{Z^{\omega}}\cdot \frac{\omega_{0}}{1-\omega_x}\prod_{i=1}^{x-1}\frac{\omega_{i}}{1-\omega_{i}} &\text{ if $x > 0$}.\\
    \end{cases}
\end{equation}
Since we shall be working extensively with the stationary measure, let us introduce some notation at this point. We define
\begin{equation}
    \label{e:potential-definition}
    V^{\omega}(x) 
    = 
    \begin{cases}
        -\sum_{i=x+1}^{-1} \log \frac{1 - \omega_i}{\omega_i} 
        &\text{ if } x<0,\\
        0 
        &\text{ if } x = 0,\\
        \sum_{i=1}^{x-1}  \log \frac{1 - \omega_i}{\omega_i} 
        &\text{ if } x>0.
    \end{cases}
\end{equation}
Next, set 
\begin{equation}
    \widetilde{V}^{\omega}(x) = 
    \begin{cases}
        -\log\left(\dfrac{1 - \omega_{0}}{\omega_{x}}\right)+V^{\omega}(x)&\text{ if $x < 0$},\\
        0 &\text{ if $x = 0$},\\
        -\log\left(\dfrac{\omega_{0}}{1-\omega_x}\right)+V^{\omega}(x)
        &\text{ if $x > 0$}.\\
    \end{cases}
\end{equation}
We can then write
\begin{equation}
    \pi^{\omega}(x) = \dfrac{1}{Z^{\omega}}\cdot e^{-\widetilde{V}^{\omega}(x)}
\end{equation}
where
\begin{equation}
\label{e:zdef2}
    Z^{\omega}=\sum_{x\in \mathbb{Z}} e^{-\widetilde{V}^{\omega}(x)}.
\end{equation} 
Although $Z^{\omega}<\infty$ almost surely, one can check that $E_P[Z^{\omega}]=\infty$, and the origin of the power law tail in \Cref{t:main} is the contribution coming from certain $\omega$ with large values of $Z^{\omega}$. To estimate these contributions, the following easy lemma will be crucial for us.\footnote{We shall primarily be working with the objects $-V^{\omega}(\cdot)$ and $-\widetilde{V}^{\omega}(\cdot)$. Although algebraically it would have been more convenient to define as $V^{\omega}$ what is now defined as  $-V^{\omega}$, we have not done so with a view to using the letter $V$ for the potential, as is customary.}

\begin{lemma}
    \label{l:ward}
    For each $a>0$ and $x\in \mathbb{Z}$, we have 
    $$E_P\left[ e^{-\frac{1}{2}V^{\omega}(x)}\right]=1;$$
    $$E_P\left[ e^{-\frac{1}{2}\widetilde{V}^{\omega}(x)}\right]=1.$$
\end{lemma}

\begin{proof}
    
    For $x=0$, the  lemma is immediate. By symmetry, we only need to prove the result for $x\ge 1$. We have, for all $x\ge 1$
    \begin{equation}
        \label{e:ward1}
        E_P\left[ \biggl( \frac{\omega_x}{1-\omega_x}\biggr)^{1/2}\right]=\dfrac{1}{\operatorname{B}\left(\frac{a}{2},\frac{a+1}{2}\right)}\int_{0}^{1} y^{\frac{a}{2}-1+\frac{1}{2}}(1-y)^{\frac{a+1}{2}-1-\frac{1}{2}}~dy= \dfrac{\operatorname{B}\left(\frac{a+1}{2},\frac{a}{2}\right)}{\operatorname{B}\left(\frac{a}{2},\frac{a+1}{2}\right)}=1.
    \end{equation}
    Since $\omega_x$ are independent, it follows immediately that 
    $$E_P\left[ e^{-\frac{1}{2}V^{\omega}(x)}\right]=1$$
    for all $x\ge 1$. For the second part of the lemma observe that  since $\omega_0\sim \operatorname{Beta}(\frac{a}{2},\frac{a}{2})$, and for $x>0$,  $1-\omega_x\sim \operatorname{Beta}(\frac{a+1}{2},\frac{a}{2})$ and these are independent, we get that 
    \begin{equation}
        \label{e:ward2}
        E_P\left[ \biggl(\frac{\omega_0}{1-\omega_x}\biggr)^{1/2} \right]=E_P[\omega_0^{1/2}]\cdot E_P[(1-\omega_x)^{-1/2}]=\dfrac{\operatorname{B}\left(\frac{a+1}{2}, \frac{a}{2}\right)}{\operatorname{B}\left(\frac{a}{2},\frac{a}{2}\right)}\cdot \dfrac{\operatorname{B}\left(\frac{a}{2}, \frac{a}{2}\right)}{\operatorname{B}\left(\frac{a+1}{2},\frac{a}{2}\right)}=1.
    \end{equation}
    Since $\frac{\omega_0}{1-\omega_x}$ is independent of $V^{\omega}(x)$ we get 
    $$E_P\left[ e^{-\frac{1}{2}\widetilde{V}^{\omega}(x)}\right]=1$$
    for all $x\ge 1$, as required.
\end{proof}

\subsubsection*{Hitting and return times}

For $y \in \mathbb Z$, we shall use the standard notation for hitting and return times:
\begin{align*}
T_y^+ 
&:= 
\inf\{n > 0 : X_n = y\},\\
T_y 
&:= 
\inf\{n\ge 0 : X_n = y\}.
\end{align*}

We shall need the following two standard formulae for expected return times and first hitting probabilities for birth-death chains. 

\begin{itemize}
    \item \textbf{Expected return time}

        The expected time to return to $0$ is
        \begin{equation}
        \label{e:returntime}
            E^{\omega}_0[T_0^+] = \frac{1}{\pi^{\omega}(0)}=Z^{\omega}.
        \end{equation}

    \item \textbf{First hitting probability}

        For $b_1,y,b_2\in \mathbb{Z}$ with $0\le b_1<y<b_2$, the probability that the chain $X^{\omega}_n$ started at $y$ hits $b_2$ before it hits $b_1$ is given by
        \begin{align}
        \label{e:hitting}
             P^{\omega}_y(T_{b_2} < T_{b_1}) 
             &= \frac{\sum_{k = b_1}^{y - 1} \prod_{i = b_1 + 1}^{k} \frac{1 - \omega_i}{\omega_i}}{\sum_{k = b_1}^{b_2 - 1} \prod_{i = b_1 + 1}^{k}\frac{1 - \omega_i}{\omega_i}}\nonumber\\
             &= \frac{\sum_{k = b_1}^{y - 1} e^{V^{\omega}(k+1)-V^{\omega}(b_1+1)}}{\sum_{k = b_1}^{b_2 - 1} e^{V^{\omega}(k+1)-V^{\omega}(b_1+1)}}.
        \end{align}
\end{itemize}

Over the next two subsections we shall provide the proofs of the upper and lower bounds in \Cref{t:main}, modulo a few technical lemmas that we show in \Cref{s:proofs}; see \Cref{p:return-time-upper-bound,p:return-time-lower-bound} respectively. These, together, furnish the proof of \Cref{t:main}. 

\subsection{Upper Bound}
Our goal in this section is to prove the following result. 

{\begin{proposition}
\label{p:return-time-upper-bound}
    For each $a>0$, there exists $C(a)>0$ such that for all $n \ge 1$,
    \begin{equation*}
        \mathbb P_0(T_0^+ \ge n) \le C \cdot n^{-\frac{1}{2}}. 
    \end{equation*}
\end{proposition}}

The proof of \Cref{p:return-time-upper-bound} uses \eqref{e:returntime} together with Markov's inequality. The main technical lemma required is the following.

\begin{lemma}
\label{l:partition-function-tail-bound}
For each $a>0$, there exists $C_0>0$ such that for all $y>0$,
\begin{equation}
    \label{e:partition-function-tail-bound}
    P\left(Z^{\omega} \ge y\right) \le C_0\cdot y^{-\frac{1}{2}}.
\end{equation}
\end{lemma}
The proof of \Cref{l:partition-function-tail-bound} is an easy consequence of \cite[Theorem 5]{Kesten_RandomDifferenceEquations_1973} where a similar result was established (see also \cite{Goldie_ImplicitRenewalTheory_1991}) and will be provided in \Cref{s:proofs}.

\begin{proof}[Proof of \Cref{p:return-time-upper-bound}.]

Let $a>0$ be fixed for the rest of the proof. Clearly, by adjusting $C$, it suffices to prove the proposition for $n$ sufficiently large. Our starting point is \Cref{l:LERRW-RWRE-equivalence} which allows us to write
\begin{equation*}
    \mathbb{P}_0(T_0^{+}\ge n)=E_{P}[P^{\omega}_0(T_0^{+}\ge n)].
\end{equation*}
We want to estimate $P^{\omega}_0(T_0^{+}\ge n)$ in terms of $E^{\omega}_0[T_0^{+}]$ for which we have an explicit expression \eqref{e:returntime}. A direct application of Markov's inequality will give 
\begin{equation*}
    P^{\omega}_0(T_0^{+}\ge n)\le \frac{1}{n} E^{\omega}_0[T_0^+];
\end{equation*}
since $E_P[Z^{\omega}]=\infty$, this is not immediately useful. We want to use the (trivially) stronger bound  
\begin{equation*}
    P^{\omega}_0(T_0^{+}\ge n)\le \frac{1}{n} E^{\omega}_0[T_0^+] \wedge 1
\end{equation*}
and with this in mind we write 
\begin{equation*}
    P^{\omega}_0(T_0^+ \ge n)
    = 
    P^{\omega}_0(T_0^+ \ge n) \cdot \mathds{1}_{E^{\omega}_0\left[T_0^+\right] < n}
    + 
    P^{\omega}_0(T_0^+ \ge n) \cdot \mathds{1}_{E^{\omega}_0\left[T_0^+\right] \ge n}.
\end{equation*}
We shall control the contribution of the two terms above separately. The second term can be directly controlled using \Cref{l:partition-function-tail-bound} and with the truncation, the first term is amenable to Markov's inequality followed by another application of \Cref{l:partition-function-tail-bound}. We shall show that for some $C>0$ and $n$ large enough 
\begin{equation}
    \label{e:Zsmall1}
    E_P\left[P^{\omega}_0(T_0^+ \ge n) \cdot \mathds{1}_{E^{\omega}_0\left[T_0^+\right] < n}\right] 
    \le
    C\cdot n^{-1/2};
\end{equation}
\begin{equation}
    \label{e:Zlarge1}
    E_P\left[P^{\omega}_0(T_0^+ \ge n) \cdot \mathds{1}_{E^{\omega}_0\left[T_0^+\right] \ge n}\right] \le C \cdot n^{-1/2}.
\end{equation}
Clearly, \eqref{e:Zsmall1} and \eqref{e:Zlarge1} together complete the proof of the proposition. 

We start with the proof of \eqref{e:Zlarge1}. Since $P^{\omega}_0(T_0^+ \ge n)\le 1$ it follows that 
\begin{equation}
    E_P\left[
        P^{\omega}_0(T_0^+ \ge n) 
        \cdot 
        \mathds{1}_{E^{\omega}_0\left[T_0^+\right] \ge n}
    \right] 
    \le 
    E_P\left[\mathds{1}_{E^{\omega}_0\left[T_0^+\right] \ge n}\right]
    =
    P(Z^{\omega}\ge n),
    \label{e:large-return-time-contribution}
\end{equation}
using \eqref{e:returntime}. It now follows from \Cref{l:partition-function-tail-bound} that 
\begin{equation*}
    E_P\left[
        P^{\omega}_0(T_0^+ \ge n) 
        \cdot 
        \mathds{1}_{E^{\omega}_0\left[T_0^+\right] \ge n}
    \right] 
    \le 
    C_0 \cdot n^{-1/2},
\end{equation*}
establishing \eqref{e:Zlarge1}. 

To prove \eqref{e:Zsmall1}, we use Markov's inequality and \eqref{e:returntime} to write  
\begin{equation}\label{e:Markov ineq return time upper bound}
    E_P\left[
        P^{\omega}_0(T_0^+ \ge n) 
        \cdot 
        \mathds{1}_{E^{\omega}_0\left[T_0^+\right] < n}
    \right] 
    \le 
    E_P\left[
        \frac{E^{\omega}_0\left[T_0^+ \right]}{n} 
        \cdot 
        \mathds{1}_{E^{\omega}_0\left[T_0^+
        \right] < n}
    \right]
    =
    \frac{1}{n} E_P[Z^{\omega}\mathds{1}_{\{Z^{\omega}< n\}}].
\end{equation}
Since $Z^\omega>0$, we get
\begin{align*}
    \label{e:Zsmall2}
    \frac{1}{n} E_P\left[Z^{\omega} \cdot \mathds{1}_{Z^{\omega} < n}\right]
    &= \frac{1}{n}\int_{0}^{\infty} P\left(Z^{\omega} \cdot \mathds{1}_{Z^{\omega} < n} > y \right) \, dy \nonumber\\
    &= \frac{1}{n}\int_{0}^{n} P\left(n > Z^{\omega} > y \right) \, dy \nonumber\\
    &\le \frac{1}{n}\int_{0}^{n} P\left(Z^{\omega} > y \right) \, dy \nonumber\\
    &\le 
    \frac{C_0}{n}\int_{0}^{n} \min(1,y^{-\frac{1}{2}}) \, dy= \frac{C_0}{n}(2n^{1/2}-1),
\end{align*}
where the last inequality follows from \Cref{l:partition-function-tail-bound} (and the fact that a probability is always bounded by 1). 
Using \eqref{e:Markov ineq return time upper bound} we get for some $C>0$ and all large enough $n$
\begin{equation*}
    E_P\left[P^{\omega}_0(T_0^+ \ge n) \cdot \mathds{1}_{E^{\omega}_0\left[T_0^+\right] < n}\right] 
    \le C \cdot n^{-1/2},
\end{equation*}
establishing \eqref{e:Zsmall1}. This completes the proof of the proposition.   
\end{proof}

\subsection{Lower Bound}

Our objective in this section is to prove the following proposition which gives the lower bound in \Cref{t:main}.

{\begin{proposition}
\label{p:return-time-lower-bound}
For each $a>0$, there exist $C(a)>0$ and $n_0 \in \mathbb Z^+$ such that for all $n > n_0$, 
\begin{equation*}
    \mathbb P_0(T_0^+ \ge n) 
    \ge 
    C^{-1} \cdot n^{-\frac{1}{2}}.
\end{equation*}  
\end{proposition}}

As explained in the introduction, the idea of the proof of \Cref{p:return-time-lower-bound} is to construct an (optimal up to constants, in terms of the probability lower bound) class of environments $\omega$ such that the event $\{T_0^{+}\ge n\}$ becomes typical for $X_n^{\omega}$ (started at $0$). Let us next define this class of environments.

  Let $x_{\max}=x_{\max}(\omega)$ be such that 
  $$\max_{x>1} e^{-V^{\omega}(x)}=e^{-V^{\omega}(x_{\max})};$$
  $x_{\max}$ is almost surely well defined since $V^{\omega}(x)\to \infty$ almost surely as $x\to \infty$. 
  
  Let us define the events 
  $$A_1=\left\{\omega: e^{-V^{\omega}(x_{\max})} \ge n\right\};$$
$$A_2=\left\{\omega: \sum_{k=1}^{x_{\max}}e^{V^{\omega}(k)}\le C_1\right\}$$
  for some $C_1$ sufficiently large to be specified later (notice that we are bounding $e^{V}$ rather than $e^{-V}$ i.e.\ the sum of the inverses of the weights). 
  Let us set $$A=A_1\cap A_2.$$
  \Cref{p:return-time-lower-bound} will follow from the next two lemmas.

\begin{lemma}
    \label{l:problb}
    For each $a>0$, there exist $C_1,C_2>0$ such that for all $n$ sufficiently large and $A$ defined as above {with this choice of $C_1$} we have 
    \begin{equation*}
        P(A)\ge C_2^{-1}\cdot n^{-1/2}.
    \end{equation*}
\end{lemma}

\begin{lemma}
    \label{l:returnonA}
    For each $a>0$, there exists $c_1>0$ such that for all $n$ sufficiently large and for all $\omega\in A$ we have 
    $$P^{\omega}_1(T_0\ge n)\ge c_1.$$
\end{lemma}

To prove {\Cref{l:problb}, we use the Cram\'er-Lundberg estimate to bound $P(A_1)$ from below. We then show that $P(A_2\mid A_1)$ is bounded below by a constant independent of $n$, if only $C_1$ is chosen sufficiently large. This bound is the more interesting one because, normally, $V^\omega(k)$ tends to $\infty$ and an estimate such as in $A_2$ would not hold. But we are conditioning on $A_1$ i.e.\ on $V$ being large negative somewhere, and this tilts $V$ all the way to the point of conditioning. This is analogous to the well-known fact that conditioning Brownian motion on being large at some point is the same as adding to unconditioned Brownian bridge a linear drift. 

The idea of \Cref{l:returnonA} which (essentially) shows that, on $A$, $\{T_0^+\ge n\}$ is typical, is the following: $A_2$ ensures that the walk $X^{\omega}_n$ started from $1$ reaches $x_{\max}$ before $0$ with probability bounded away from $0$ whereas $A_1$ ensures that once it reaches $x_{\max}$, the time it takes to hit $0$ is at least $n$ with (uniformly) positive probability. Postponing the proofs of these two lemmas to \Cref{s:proofs}, let us now complete the proof of \Cref{p:return-time-lower-bound}.}

\begin{proof}[Proof of \Cref{p:return-time-lower-bound}.]
Let $a>0$ be fixed and let $C_1,C_2,c_1$ be such that the conclusions of \Cref{l:problb,l:returnonA} hold. Observe that 
$P^{\omega}_0(T^{+}_0 \ge n\mid X^{\omega}_1=1) { = P^{\omega}_1(T_0\ge n - 1)} \ge P^{\omega}_1(T_0\ge n)$ and therefore by \Cref{l:returnonA} we have for all $n$ sufficiently large 

$$P^{\omega}_0(T^{+}_0 \ge n)\ge P^{\omega}_0(X_1^{\omega}=1)P^{\omega}_1(T_0\ge n)=\omega_0 P^{\omega}_1(T_0\ge n)\ge \omega_0c_1 \mathds{1}_{\omega\in A}.$$

Observing that $\omega_0$ is independent of $A$ (indeed, $A$ only depends on $\omega_x$ for $x\ge 1$) we get using \Cref{l:problb} (and \Cref{l:LERRW-RWRE-equivalence})

$${\mathbb{P}_0(T_0^+\ge n)}=E_P[P^{\omega}_0(T_0^{+}\ge n)]\ge E_P[\omega_0]c_1P(A)\ge \frac{1}{2}C_2^{-1}c_1 \cdot n^{-1/2}.$$
The proposition follows by taking $C=2C_2c_1^{-1}$.
\end{proof}

The next section is devoted to the proofs of \Cref{l:partition-function-tail-bound,l:problb,l:returnonA}.

\section{Proofs of Lemmas}
\label{s:proofs}

\subsection{Proof of \Cref{l:partition-function-tail-bound}}

Recall from \eqref{e:zdef2} that 

$$Z^{\omega}=1
    +
    \sum_{x<0} e^{-\widetilde{V}^{\omega}(x)} 
    + 
    \sum_{x>0}e^{-\widetilde{V}^{\omega}(x)}.$$

By symmetry of the joint distribution of $\widetilde{V}^{\omega}(x)$ about $x=0$, it suffices to only consider the sum over all $x>0$ and prove the following lemma. 

\begin{lemma}
    \label{l:tailz}
    Let $a>0$ be fixed. There exists $C^*>0$ such that for all $y>0$,
    $$P\left( \sum_{x>0} e^{-\widetilde{V}^{\omega}(x)}\ge y\right) \le C^*  y^{-1/2}.$$
\end{lemma}
\begin{proof}
    This follows from \cite[Theorem 5]{Kesten_RandomDifferenceEquations_1973}. To match our notation with \cite{Kesten_RandomDifferenceEquations_1973}, let us write, for $k\ge 1$,
    $Q_k=\frac{1}{1-\omega_k}, M_{k}=\frac{\omega_k}{1-\omega_k}$. Further, write 
    $$R=\sum_{k=1}^{\infty} Q_k\prod_{i=1}^{k-1}M_i.$$
    We then have
    \begin{equation}
        \label{e:RZ}
        \sum_{x>0} e^{-\widetilde{V}^{\omega}(x)}=\omega_0R.
    \end{equation}

We apply \cite[Theorem 5]{Kesten_RandomDifferenceEquations_1973} with the exponent $\kappa = 1/2$. We first verify the assumptions of that theorem. 

By definition, $(M_i,Q_i)_{i\ge 1}$ are i.i.d, with $M_i,Q_i > 0$. We have established (see \eqref{e:mean-log-bias}, \eqref{e:ward1}, \eqref{e:ward2}) that, 
\begin{align*}
    E_P[\log M_1] &< 0\\
    E_P[M_1^{1/2}]&=1\\
    0 < E_P[Q_1^{1/2}]&<\infty.
\end{align*}
Moreover, for \ $0 <\varepsilon <\frac{a}{2}$, since
$$E_P[M_1^{1/2 + \varepsilon}] = E_P[\omega_1^{1/2 + \varepsilon}(1-\omega_1)^{-1/2 - \varepsilon}] < \infty,$$ we get
$$E_P[M_1^{1/2}\log^+M_1] < \infty.$$ 
Also, $\log M_1$ has a continuous distribution, hence is non-arithmetic, and since 
$Q_1 = 1 + M_1$, we get
$$P(Q_1 = (1 - M_1)r) = 0$$
for each fixed $r$.
Therefore, applying \cite[Theorem 5]{Kesten_RandomDifferenceEquations_1973} with $\kappa=\frac{1}{2}$ there exist $y_0,C'>0$ such that for all $y>y_0$
$$P(R>y)\le C'y^{-1/2}.$$
Taking $C^*=\max(C',y_0^{1/2})$ gives $P(R>y)\le C^*y^{-1/2}$ for all $y$. 
Notice further that $\omega_0$ is independent of $R$.
    
The lemma follows now from \eqref{e:RZ} and the fact that $\omega_0\in (0,1)$.
\end{proof}

\subsection{Proof of \Cref{l:returnonA}}
We prove \Cref{l:returnonA} first as the proof is shorter. 
As explained already, the idea behind our construction of $A$ is that for any $\omega\in A$, the walk $X^{\omega}_n$ started at $1$ reaches $x_{\max}$ before $0$ with positive probability, and with probability bounded away from $0$, the walk $X^{\omega}_n$ started at $x_{\max}$ takes at least $n$ steps to hit 0. By the Markov property we have, for any fixed $\omega$, 

$$P^{\omega}_1(T_0\ge n)\ge P^{\omega}_{1}(T_{x_{\max}}<T_0)P^{\omega}_{x_{\max}}(T_0\ge n)$$ and therefore \Cref{l:returnonA} follows from the following two lemmas together with the fact that $A=A_1\cap A_2$.

\begin{lemma}
    \label{l:A2use}
     Let $a>0$ be fixed. For all $n$ sufficiently large and for all $\omega\in A_2$ we have 
    $$P^{\omega}_{1}(T_{x_{\max}}<T_0)\ge \frac{1}{C_1} $$
    where $C_1$ is as in the definition of $A_2$.
\end{lemma}

\begin{proof}
    By \eqref{e:hitting} with $b_1=0$, $b_2=x_{\max}$ and $y=1$ and the fact that $V^{\omega}(1)=0$, we have for any $\omega$ 
    $$ P^{\omega}_{1}(T_{x_{\max}}<T_0)= \dfrac{1}{\sum_{k=1}^{x_{\max}} e^{V^{\omega}(k)}}.$$
    The lemma follows immediately since $\sum_{k=1}^{x_{\max}} e^{V^{\omega}(k)}\le C_1$ by definition of $A_2$. 
\end{proof}

\begin{lemma}
    \label{l:A1use}
    For each $a>0$, there exists $c_2>0$ such that for all $n$ sufficiently large and for all $\omega\in A_1$ we have 
    $$P^{\omega}_{x_{\max}}(T_0\ge n)\ge c_2. $$
\end{lemma}

\begin{proof}
 We shall show that for all $\omega$ in $A_1$, 
 \begin{equation}
     \label{e:returnpi}
     P^{\omega}_{x_{\max}}(T_{0}<T^{+}_{x_{\max}})\le \frac{1}{n}.
 \end{equation}
 Notice that if the walk $X^{\omega}_n$ started from $x_{\max}$, returns to $x_{\max}$ at least $n$ times before hitting $0$, then clearly $T_0\ge n$. By the Markov property and \eqref{e:returnpi}, therefore, we have 
    \begin{equation}
        \label{e:power}
        P^{\omega}_{x_{\max}}(T_0\ge n)\ge (P^{\omega}_{x_{\max}}(T^{+}_{x_{\max}}<T_0))^{n}\ge \left(1-\frac{1}{n}\right)^{n}
    \end{equation}
which is bounded away from $0$, completing the proof of the lemma. 

It remains to establish \eqref{e:returnpi}. One can, of course, show this directly using \eqref{e:hitting}; we will provide a more generic proof. 

Notice first that $P^{\omega}_{x_{\max}}(T_{0}<T^{+}_{x_{\max}})$ does not depend on $\omega_0$, and therefore 
$$P^{\omega}_{x_{\max}}(T_{0}<T^{+}_{x_{\max}})=P^{\widetilde{\omega}}_{x_{\max}}(T_{0}<T^{+}_{x_{\max}})$$
where $$\widetilde{\omega}_x=\omega_x+(1-\omega_0)\mathds{1}_{x=0};$$
i.e., $\widetilde{\omega}$ equals $\omega$ everywhere except at 0 where it equals $1$. The chain corresponding to $P^{\widetilde{\omega}}$ is almost surely (over the randomness of the marginals $\omega_x:x\ge 1$) an irreducible positive recurrent birth-death chain on non-negative integers with a reflecting barrier at 0. By a standard application of the first moment method 
$$P^{\widetilde{\omega}}_{x_{\max}}(T_{0}<T^{+}_{x_{\max}})\le E^{\widetilde{\omega}}_{x_{\max}}(\text{number of visits to } 0~ \text{before } T^+_{x_{\max}})=\frac{\pi^{\widetilde{\omega}}(0)}{\pi^{\widetilde{\omega}}(x_{\max})}$$
where at the last step we have used a standard identity for irreducible positive recurrent Markov chains (see e.g.\ \cite[Lemma~2.6]{AldousFill_ReversibleMarkovChains_2002}). Now, by definition of $A_1$ (and since $V^{\omega}(x_{\max})=V^{\widetilde{\omega}}(x_{\max})$) we have
$$\frac{\pi^{\widetilde{\omega}}(x_{\max})}{\pi^{\widetilde{\omega}}(0)}=e^{-V^{\omega}(x_{\max})} \cdot \frac{1}{1-\omega_{x_{\max}}}\ge n;$$
establishing \eqref{e:returnpi}.  
\end{proof}

\subsection{Proof of \Cref{l:problb}}
\Cref{l:problb} will follow from the next two lemmas. The first one, which gives a lower bound for $P(A_1)$, is a direct consequence of the Cram\'er-Lundberg estimate. 

\begin{lemma}
 \label{l:cl}  
  For each $a>0$, there exists $C>0$ such that for all $n$ sufficiently large and $A_1$ defined as above we have 
   {\begin{equation*}
        P(A_1)\ge C^{-1} \cdot n^{-1/2}.
    \end{equation*}}
\end{lemma}
\begin{proof}
    Observe that  
    $$-V^{\omega}(x+1)=\sum_{i=1}^{x} \log \frac{\omega_i}{1-\omega_i},$$
    is a random walk with i.i.d.\ increments $\log \frac{\omega_i}{1-\omega_i}$ which have negative mean and Lundberg exponent $1/2$ (\Cref{l:ward}). The Cram\'er-Lundberg estimate (see e.g.\ \cite[Ch.~XIII, \S5, Theorems~5.2-5.3]{Asmussen_AppliedProbabilityQueues_2003} --- his $\kappa$ is the log of the exponential moment, see the beginning of Ch.~XIII) says that there exists a positive finite constant $\widetilde{C}$ such that
    $$P\left(\max_{x\ge 1}-V^{\omega}(x)\ge t\right)=(\widetilde{C}+o(1))e^{-\frac{1}{2}t}$$
    as $t\to \infty$. The lemma follows from observing that $A_1=\{\max_{x\ge 1}-V^{\omega}(x)\ge \log n\}$. 
\end{proof}
\begin{lemma}
    \label{l:A2}
     For each $a>0$, there exists $C_1>0$ such that for all $n$ sufficiently large and $A_1, A_2$ defined as above we have 
    \begin{equation*}
        P(A_2\mid A_1)\ge \frac{1}{2}.
        \end{equation*}
\end{lemma}

Postponing the proof of \Cref{l:A2} for now, we first complete the proof of \Cref{l:problb}. 

\begin{proof}[Proof of \Cref{l:problb}.]
    Since $A = A_1 \cap A_2$, \Cref{l:cl,l:A2}
give
\[
P(A) = P(A_1)P(A_2\mid A_1) \ge \frac{1}{2}C^{-1} n^{-1/2}.
\]
After adjusting the constant, this proves \Cref{l:problb}.
\end{proof}

Before proving \Cref{l:A2} we need some basic large deviation properties of the random walk $-V^{\omega}(\cdot)$ which we study now. 

\subsubsection{\texorpdfstring{Large deviations for $-V^\omega(\cdot)$}{Large deviations for -V}} 
Let us set, 
$$E_{P}\left[ \log \frac{\omega_1}{1-\omega_1}\right]=\mu<0.$$
Set 
\begin{align*}
    \Lambda(\lambda):=&\log E_P\left[\exp\biggl(\lambda\log \frac{\omega_1}{1-\omega_1}\biggr)\right]\\
    =&\log \operatorname{B}\left(\frac{a}{2}+\lambda, \frac{a+1}{2}-\lambda\right)- \log \operatorname{B}\left(\frac{a}{2}, \frac{a+1}{2}\right).
\end{align*}
Observe that $\Lambda$ is finite (and in fact analytic) on $(-\frac{a}{2},\frac{a+1}{2})$. Let $I$ denote the Legendre transform of $\Lambda$
$$I(s):=\sup_{\lambda} (\lambda s -\Lambda (\lambda)).$$
The following lemma is a restatement of the standard Cram\'er's theorem (see e.g.\ \cite[Chapter~2]{DemboZeitouni_LargeDeviationsTechniques_2010}) in our set-up. 
\begin{lemma}
    \label{l:cramer}
    For any $k\ge 1$ and all $s\ge \mu$, we have 
    $$P\left( -V^{\omega}(k+1) \ge sk \right) \le e^{-kI(s)}.$$
    Also, for all $s\ge \mu$, 
    $$\lim_{k\to \infty} \frac{1}{k}\log P\left( -V^{\omega}(k+1) \ge sk \right) = -I(s).$$
\end{lemma}

The next lemma records some useful properties of $I$.

\begin{lemma}
    \label{l:Iprop}
    Let $a>0$ be fixed. Set $s^*=\Lambda'(\frac{1}{2})= \psi\left(\frac{a+1}{2}\right) -\psi\left(\frac{a }{2}\right)$. Then 
    \begin{enumerate}
        \item[(i)] 
        $$ \frac{I(s^*)}{s^*}=\frac{1}{2}.$$
        \item[(ii)] Given $\epsilon>0$, there exists $\delta>0$ such that for all $s\in (0,\infty)\setminus [s^*-\epsilon,s^*+\epsilon]$, we have 
        $$\frac{I(s)}{s}-\frac{1}{2}>\delta.$$ 
    \end{enumerate}
\end{lemma}

\begin{proof}
It is easy to see (from the fact $\lim_{z\to 0+}\psi(z)=-\infty$) that 
$$\lim_{\lambda\to \left(\frac{a+1}{2}\right)^-} \Lambda'(\lambda)=\infty.$$ The Legendre duality then implies that {$I$} is differentiable on $[\mu,\infty)$ and in this domain $I'$ is the inverse function of $\Lambda'$. 

The Legendre duality also implies that 
$$I(s)=sI'(s)-\Lambda(I'(s))$$ for all $s\in (0,\infty)$. Since we defined $s^* = \Lambda'\left(\frac{1}{2}\right)$
we get $I'(s^*)=\frac{1}{2}$. Further, $\Lambda(1/2)=0$ (\Cref{l:ward}) and hence 
$$I(s^*)=\frac{s^*}{2}-\Lambda(1/2)=\frac{s^*}{2},$$
proving (i).

For $(ii)$, note that, for $s\in (0,\infty)$,
$$g(s)=\frac{I(s)}{s}=I'(s)-\frac{\Lambda(I'(s))}{s}.$$
Differentiating the above,
\begin{align*}
    g'(s) = I''(s)-\frac{I''(s)\Lambda'(I'(s))}{s}+\frac{\Lambda(I'(s))}{s^2}=\frac{\Lambda(I'(s))}{s^2}.
\end{align*}
Since $\Lambda'$ is strictly increasing, so is $I'$. Since $I'(s^*)=1/2$, $\Lambda(1/2)=0$, and $\Lambda$ is strictly increasing on $(I'(0), (a+1)/2)$ (as $\Lambda'(I'(0)) = 0$), it follows that  $g'<0$ on $(0,s^*)$ and $g'>0$ on $(s^*,\infty)$. This completes the proof of (ii). 
\end{proof}

\subsubsection{Proof of \Cref{l:A2}}

Now we come back to the proof of \Cref{l:A2}. Recall the $s^*$ defined in \Cref{l:Iprop}. Let us set 
$$ x^*=\left\lceil\frac{\log n}{s^*}\right\rceil.$$ The first step of proving \Cref{l:A2} is to show that $x_{\max}$ is with high probability localized near $x^*$.

\begin{lemma}
    \label{l:xmax}
    Let $a>0$ be fixed. For every $\epsilon>0$, there exists $\delta>0$ such that for all $n$ sufficiently large,
    $$P\left(x_{\max}\notin [(1-\epsilon)x^*, (1+\epsilon)x^*]\mid A_1\right)\le n^{-\delta}.$$
\end{lemma}
\begin{proof}
    Fix $\epsilon>0$. Observe that, by \Cref{l:cl} it suffices to show that there exists $\delta>0$ such that 
    $$P(\exists y\notin [(1-\epsilon)x^*,(1+\epsilon)x^*]: e^{-V^{\omega}(y)}\ge n)\le \frac{1}{n^{1/2+\delta}}.$$
    The proof will have two steps controlling different ranges of $y$. 

    \textbf{Step 1:}
    We shall show that there exists $C_3>0$ such that for all $y\ge 2$ we have 
    \begin{equation}
        \label{e:tailzlarge}
        P\left( \sum_{x> C_3\log y} e^{- V^{\omega}(x)}\ge y\right) \le y^{-3/4}.
    \end{equation}
This will imply 
   $$P(\exists y>C_3\log n : e^{-V^{\omega}(y)}\ge n)\le \frac{1}{n^{3/4}}.$$

   The estimate \eqref{e:tailzlarge} is an easy consequence of the exponential decay of $e^{-V^{\omega}(y)}$; we provide a proof for completeness. 
   It is easy to see (e.g.\ one could use \eqref{e:ward1} and Cauchy-Schwarz inequality) that there exists $c_1>0$ such that 
  $$E_P\left[ \biggl( \frac{\omega_x}{1-\omega_x}\biggr)^{1/4}\right]=e^{-c_1}<1.$$
  This 
  shows that there exists $c_2 > 0$ such that for each $x>2$ we have 
  \begin{equation}
      \label{e:decay}
      E_P\left[e^{-\frac{1}{4} V^{\omega}(x)}\right]\le e^{-{c_2} x}.
  \end{equation}
  For $x>C_3\log y$, define 
  $$B_x=\left\{e^{- V^{\omega}(x)} \ge e^{-\frac{{c_2}x}{2}}\right\}.$$ 
  Clearly, on $\bigcap_{x>C_3\log y} B_x^c$ one has 
  \begin{equation}
      \label{e:ax1}
      \sum_{x> C_3\log y} e^{- V^{\omega}(x)}\le \sum_{x>C_3\log y} e^{-\frac{{c_2} x}{2}}.
  \end{equation} 
  Using \eqref{e:decay} together with Markov's inequality we get 
  $$P(B_x)=P\left(e^{-\frac{1}{4} V^{\omega}(x)} \ge e^{-\frac{{c_2} x}{8}}\right) \le e^{-\frac{7}{8}{c_2} x} $$ and therefore 

  \begin{equation}
      \label{e:ax2}
      P\left(\bigcup_{x>C_3\log y} B_x\right)\le \sum_{x>C_3\log y} e^{-\frac{7{c_2} x}{8}}.
  \end{equation}
  One can choose $C_3$ sufficiently large such that for all $y\ge 2$ one has 
  $$ \sum_{x>C_3\log y} e^{-\frac{{c_2} x}{2}} \le y$$
  and 
  $$\sum_{x>C_3\log y} e^{-\frac{7{c_2} x}{8}} \le {y^{-3/4}}.$$
  These, together with \eqref{e:ax1} and \eqref{e:ax2} complete the proof of \eqref{e:tailzlarge}.

\textbf{Step 2:}    
    Now for any $y\in [2,C_3\log n]$ and $y\notin [(1-\epsilon)x^*, (1+\epsilon)x^*],$
   observe that by \Cref{l:cramer} we have
   $$P(-V^{\omega}(y)\ge \log n)\le e^{-(y-1)I(\frac{\log n}{y-1})}=n^{-\frac{I(s_y)}{s_{y}}}$$
   where $s_y=\frac{\log n}{(y-1)}$. Since for the range of $y$ considered, $s_y$ is bounded away from $s^*$, by \Cref{l:Iprop} it follows that 
    there exists $\delta>0$ such that for all such $y$ we have that $\frac{I(s_y)}{s_y}>\frac{1}{2}+\delta$, and therefore by a union bound we have that for some (different) $\delta$ 
    $$P(\exists y\in [2,C_3\log n]\setminus [(1-\epsilon)x^*,(1+\epsilon)x^*]: e^{-V^{\omega}(y)}\ge n)\le \frac{1}{n^{1/2+\delta}}.$$
    The proof is completed by Step 1 and Step 2 and taking a further union bound. 
\end{proof}

By the above lemma, to deal with the event $A_2$ we can focus on the case when $x_{\max}\in [(1-\epsilon)x^*, (1+\epsilon)x^*]$. We have the following two lemmas, the first of which deals with $V^{\omega}(i)$ for smaller values of $i$.
\begin{lemma}
    \label{l:smalli}
    Let $a,\epsilon>0$ and $b\in (0,s^*)$ be fixed. There exist $C_*,\delta>0$ such that for all $n$ sufficiently large and for each $i< (1-2\epsilon)x^*$ we have 
   \begin{enumerate}
       \item[(i)] For every $d>0$, 
       $$ P(-{V}^{\omega}(i+1)\le -d, x_{\max}>(1-\epsilon)x^*, e^{-V^{\omega}(x_{\max})}\ge n)\le e^{-d/2}n^{-1/2}.$$
       \item[(ii)] $$ P(-{V}^{\omega}(i+1)\le bi, x_{\max}>(1-\epsilon)x^*, e^{-V^{\omega}(x_{\max})}\ge n) \le C_*e^{-\delta i}n^{-1/2}.$$
   \end{enumerate}   
\end{lemma}

To deal with the larger values of $i$, we use the following crude estimate. 

\begin{lemma}
   \label{l:large-i}
   Let {$a>0$} be fixed. For $\epsilon > 0$ sufficiently small, there exists {$\delta>0$} such that for all $n$ sufficiently large, for all $y\in [(1-\epsilon)x^*,(1+\epsilon)x^*]$ and for all integers {$i\in [(1-2\epsilon)x^*,y)$} we have 
   {$$P(-V^{\omega}(i)<2\log i, -V^{\omega}(y)\ge \log n) \le \frac{1}{n^{1/2+\delta}}.$$}
\end{lemma}

Postponing the proofs of Lemmas \ref{l:smalli} and \ref{l:large-i} momentarily, let us first complete the proof of \Cref{l:A2}. 

\begin{proof}[Proof of \Cref{l:A2}.]
  Let $\epsilon>0$ be sufficiently small such that the conclusion of 
  \Cref{l:large-i} holds. Let $i_0$ be a parameter to be chosen (soon), and let $b$ (the parameter from \Cref{l:smalli}) be arbitrary, say $\frac12s^*$. Using \Cref{l:smalli}(i) for $i<i_0$ and \Cref{l:smalli}(ii) for $i\ge i_0$ we may estimate
  \begin{align*}
    P(\exists i<(1-2\epsilon)x^*&: -V^{\omega}(i)\le -d+bi, e^{-V^{\omega}(x_{\max})}\ge n, x_{\max}>(1-\epsilon)x^*) \\
    & \le \sum _{i<i_0}e^{-d/2}n^{-1/2}+\sum_{i\ge i_0}C_*e^{-\delta i}n^{-1/2}.
  \end{align*}
  \Cref{l:cl} tells us that $P(A_1)\ge cn^{-1/2}$ for some $c$ and hence one can choose $i_0$ sufficiently large and then (depending on $i_0$) $d$ sufficiently large such that the right-hand side is smaller than $\frac{1}{5} P(A_1)$, namely
    \begin{equation}
        \label{e:smalli}
        P(\exists i<(1-2\epsilon)x^*: -V^{\omega}(i)\le -d+bi, e^{-V^{\omega}(x_{\max})}\ge n, x_{\max}>(1-\epsilon)x^*) \le \frac{1}{5}P(A_1).
    \end{equation}
    Moving to \Cref{l:large-i}, taking a union bound over all $i,y$ satisfying the hypothesis of \Cref{l:large-i} (there are only $O(\log^2 n)$ such pairs) it follows that there exists $\delta'>0$ such that 
    \begin{equation}
    \label{e:largei}
    \begin{aligned}
    &P\Big(
        x_{\max}\in [(1-\epsilon)x^*,(1+\epsilon)x^*],
        e^{-V^{\omega}(x_{\max})}\ge n,\\
    &\qquad
        \exists i\in [(1-2\epsilon)x^*,x_{\max}]:
        -V^{\omega}(i)\le 2\log i
    \Big)
    \le \frac{P(A_1)}{n^{\delta'}}.
    \end{aligned}
\end{equation}
    
    The last observation is that on the intersection of the three events $\{x_{\max}\in [(1-\epsilon)x^*,(1+\epsilon)x^*]\}$, $\{\forall i< (1-2\epsilon)x^*: -V^{\omega}(i)\ge -d+bi\}$, $\{\forall i \in  [(1-2\epsilon)x^*, x_{\max}]: -V^{\omega}(i)\ge 2\log i\}$ we have 
    $$\sum_{i=1}^{x_{\max}} e^{V^{\omega}(i)}\le \sum_{i>0} e^{d-bi}+\sum_{i>0} i^{-2}\le C_1$$
  for some $C_1=C_1(d,b)$ sufficiently large. From a further union bound using \eqref{e:smalli}, \eqref{e:largei} and \Cref{l:xmax}, it follows that for $A_2$ defined with $C_1$ as above 
  $$P(A_2\cap A_1)\ge \frac{P(A_1)}{2},$$
  completing the proof of the lemma. 
\end{proof}

It remains to prove Lemmas \ref{l:smalli} and \ref{l:large-i}. 

\begin{proof}[Proof of \Cref{l:smalli}.]
 (i) Observe that for $i<(1-2\epsilon)x^*$, and $x_{\max}>(1-\epsilon)x^*$, 
   $-V^{\omega}(i+1)\le -d$ and $-V^{\omega}(x_{\max})\ge \log n$ implies $\max_{z\ge i+1} -V^{\omega}(z)+V^{\omega}(i+1)\ge \log n+d$. Since $-V^{\omega}$ is a random walk with i.i.d.\ increments it follows that 
   \begin{align*}
   P(-{V}^{\omega}(i+1)\le -d, x_{\max}>(1-\epsilon)x^*, e^{-V^{\omega}(x_{\max})}\ge n)
   &\le 
   P\left(\max_{x>1} -V^{\omega}(x)\ge \log n+d\right) \\
   &\le
   e^{-d/2}n^{-1/2}
\end{align*}
   where the final step follows from Lundberg's inequality \cite[Ch.~XIII, \S5, Theorem~5.1]{Asmussen_AppliedProbabilityQueues_2003}.  
   
   (ii) We shall prove this part of the lemma for $i$ sufficiently large; indeed, by Lundberg's inequality the required probability is upper bounded by $P(-V^{\omega}(x_{\max})>\log n)\le n^{-1/2}$ so for any $i_0$ and for $i<i_0$ the desired estimate can be obtained by taking $C_*=C_*(i_0)$ sufficiently large. The proof starts similarly to the proof of part (i). Observe that for $y<bi$, $-{V}^{\omega}(i+1)=y$, $x_{\max}>(1-\epsilon)x^*$ and $-V^{\omega}(x_{\max})\ge \log n$ implies $\max_{z\ge i+1} -V^{\omega}(z)+V^{\omega}(i+1)\ge \log n-y$. Since $-V^{\omega}$ is a random walk with i.i.d.\ increments, by denoting the density of $-V^{\omega}(i+1)$ by $f_i$ we can upper bound the required probability by 
    $$\int_{-\infty}^{bi} f_i(y)P(\max_{x>1} -V^{\omega}(x)>\log n-y)dy.$$
    By a discretization argument the above probability can then be upper bounded by 
  \begin{equation}
      \label{e:sumk}
      \sum_{k=1}^{\infty} P(-V^{\omega}(i+1)\in [bi-k,bi-k+1])P(\max_{x>1} -V^{\omega}(x)>\log n-bi+k-1).
  \end{equation}
Observe first that, for small fixed $\delta_1>0$, 
   $$ \sum_{k=(b+2\delta_1)i}^{\infty} P(-V^{\omega}(i+1)\in [bi-k,bi-k+1])P(\max_{x>1} -V^{\omega}(x)>\log n-bi+k-1)$$
   is upper bounded by 
   $$ P(\max_{x>1} -V^{\omega}(x)>\log n-bi+(b+2\delta_1)i-1)\le e^{1/2}e^{-\delta_1 i}n^{-1/2}$$
   by part (i). For $k< (b+2\delta_1)i$ we have, by Lundberg's inequality 
    $$P(\max_{x>1} -V^{\omega}(x)>\log n-bi+k-1)\le e^{\frac{1}{2}(bi-k+1)}n^{-1/2}.$$
    By \Cref{l:cramer} we know that if $\delta_1$ is sufficiently small then for each $k\le (b+2\delta_1)i$ we have 
    $$P(-V^{\omega}(i+1)\in [bi-k,bi-k+1])\le e^{-i I(\frac{bi-k}{i})}.$$
    The expression in \eqref{e:sumk} can then be upper bounded by 
    \begin{equation*}
\begin{aligned}
\sum_{k=1}^{(b+2\delta_1)i}
 &e^{-i I\left(\frac{bi-k}{i}\right)}
  e^{\frac{1}{2}(bi-k+1)} n^{-1/2}
  + e^{1/2-\delta_1 i}n^{-1/2} \\
&= e^{1/2}n^{-1/2}
 \left(
   e^{-\delta_1 i}
   + \sum_{k=1}^{(b+2\delta_1)i}
     e^{-i\left(
       I\left(\frac{bi-k}{i}\right)
       -\frac{1}{2i}(bi-k)
     \right)}
 \right).
\end{aligned}
\end{equation*}
    By the choice of $b$ and the range of $i$ and $k$ it follows from \Cref{l:Iprop} that there exists $\delta_2$ such that for all $k<(b+2\delta_1)i$ (so that $\frac{bi-k}{i}$ is bounded away from $s^*$) we have
    $$I\left(\frac{bi-k}{i}\right)-\frac{1}{2i}(bi-k)\ge \delta_2$$
    for some $\delta_2$ (for $k<(b-\delta_1)i$ this follows from \Cref{l:Iprop} and for $(b+2\delta_1)i> k>(b-\delta_1)i$ this follows since $\delta_1$ is sufficiently small implies $\frac{bi-k}{i}$ is bounded away from $\mu$ in this regime and hence $I$ has a uniform lower bound) and plugging this into the above bound and choosing $\delta=\frac{1}{2}\min\{\delta_1,\delta_2\}$ completes the proof of the lemma. 
\end{proof}

\begin{proof}[Proof of \Cref{l:large-i}.]
   For $i,y$ as in the statement of the lemma, observe that by \Cref{l:cramer}
   $$P(-{V}^{\omega}(i)<2\log i, -{V}^{\omega}(y)\ge \log n) \le P(-V^{\omega}(y) + V^{\omega}(i)\ge \log n-2\log i)\le e^{-(y-i)I(\widetilde{s})}$$ where $\widetilde{s}=\frac{\log n-2\log i}{y-i}$. 
   Notice that our choice of $y,i$ guarantees (by taking $\epsilon$ sufficiently small) that there exists $\widetilde{\delta}>0$ such that for all $y,i$ as above we have {$\widetilde s>s^{*}+\widetilde{\delta}$} and therefore by \Cref{l:Iprop}
   $I(\widetilde{s})> \widetilde{s}(\frac{1}{2}+2\delta)$ for some $\delta>0$. Since 
 ${(\frac{1}{2}+2\delta) (\log n-2\log i)} \ge (\frac{1}{2}+\delta)\log n$ for all $i$ as in the lemma and for all $n$ sufficiently large, it follows that  
   {$$P(-V^{\omega}(i)<2\log i, -V^{\omega}(y)\ge \log n) \le \frac{1}{n^{1/2+\delta}},$$}
   as required. 
\end{proof}

\section{Upper bound in the small-$a$ regime in higher dimensions}

The objective of this section is to prove \Cref{t:hd}, which gives an upper bound for the tail of the first return time in $\mathbb{Z}^d$ in the small $a$ regime. 

As alluded to in \Cref{s:introduction-and-motivation}, for any finite connected graph $G=(V,E)$, there exists a random conductance field $\pi=\{\pi(e):e\in E\}$ such that $\mathbb{P}^{G}_o$ (the law of LERRW on $G$ started from a fixed vertex $o$) equals the annealed law of a random walk started from $o$ with conductance field $\pi$ ($\pi$ depends on $o$, but we shall suppress this dependence in the notation). We denote the stationary measure for this walk also by $\pi$, i.e., $\pi(x):=\sum_{e\sim x}\pi(e)$ for $x\in V$ (the sum is over edges $e$ adjacent to the vertex $x$) with the normalization $\sum_{x} \pi(x)=1$. The joint density of $\pi$ is explicit, but is not required for us. As in the one-dimensional case we shall denote by $P$ the law of the conductances, and $E_P$ shall denote the expectation with respect to it.

To avoid having to define the RWRE representation of LERRW for infinite graphs, we shall be working with a torus $\mathbb{T}_N^d=[-N,N]^d$ with periodic boundary conditions, and use a truncation argument. The law of a LERRW on $\mathbb{T}_N^d$ started from the origin is denoted by $\mathbb{P}_0^N$ (we suppress the $d$-dependence). Let $A_{K,n}$ denote the set $\{x\in \mathbb{Z}^d: \|x\|_{\infty}> K\log n\}$, and $T_{A_{K,n}}$ the first hitting time of $A_{K,n}$. The small $a$ requirement in \Cref{t:hd} enters only through the following lemma. 

\begin{lemma}
    For $d\ge 2$, there exists $a_0=a_0(d)$ such that for all $a<a_0$, there exist $K=K(a)>0$ and $C=C(a)>0$ such that for all $n\ge 1$ and $N> K\log n$, 
    \label{l:local}
    $$\mathbb{P}_0^{N}(T_{A_{K,n}}\le T_0^+)\le C n^{-1}.$$
\end{lemma}

\begin{proof}
Fix $0 < s < 1/4$. There exists $c > 0$ such that for any $x \in A_{K,n}$, 
\begin{align*}
    P\left(\frac{\pi(x)}{\pi(0)} \ge e^{-c\|x\|_{\infty}}\right)
    &\le
    E_P\left[\left(\frac{\pi(x)}{\pi(0)}\right)^s\right]e^{cs\|x\|_{\infty}}\\
    &\le
    e^{-c\|x\|_{\infty}}
\end{align*}
where the first inequality follows by Markov's inequality, and the second inequality is a direct application of \cite[Theorem~2]{AngelEtAl_LocalizationLinearlyEdge_2014}, if $c$ is sufficiently small\textemdash this is precisely where the small $a$ requirement enters.
For $K$ sufficiently large, we have on an event of probability at least $1 - n^{-2}$
\begin{equation}
\label{e:localization}
    \frac{\pi(x)}{\pi(0)} \le e^{-c\|x\|_{\infty}} \le n^{-2}.
\end{equation}
Then applying \cite[Lemma~2.6] {AldousFill_ReversibleMarkovChains_2002} and \eqref{e:localization} to each $x$ in the interior boundary $\partial_{\mathrm{int}} A_{K,n}$ on this event and taking a union bound gives
\begin{align*}
    \mathbb{P}_0^{N}(T_{A_{K,n}}\le T_0^+)
    &\le c' (\log n)^{d-1} n^{-2} + n^{-2}
\end{align*}
for some $c' > 0$. We can choose $C$ sufficiently large, such that 
\begin{align*}
    \mathbb{P}_0^{N}(T_{A_{K,n}}\le T_0^+)
    &\le C n^{-1},
\end{align*}
which proves the lemma.
\end{proof}

For $N > K\log n$ with $K$ as in \Cref{l:local}, LERRW on $\mathbb{Z}^d$ and $\mathbb{T}_N^d$ both started from the origin can be coupled to stay together until they hit $A_{K,n}$. \Cref{l:local} then implies (for $a$ small) $\mathbb{P}_0(T_0^{+}\ge n)\le \mathbb{P}_0^N(T_0^{+}\ge n)+Cn^{-1}$ for some $C>0$. Therefore, \Cref{t:hd} follows from the following lemma.

\begin{lemma}
    \label{l:hdtruncated}
    For $d\ge 2$, let $a_0$ be as in \Cref{l:local}. Let $a<a_0$ be fixed and let $K$ be as in \Cref{l:local}. There exists $C=C(a)>0$ such that for all $n$ sufficiently large and $N= \lceil K\log n\rceil+1$, we have 
    $$\mathbb{P}^N_0({T_0^+\ge n})\le C(\log n)^{3d/2}n^{-1/2}.$$
\end{lemma}

For the proof of \Cref{l:hdtruncated} we need the following lemma from \cite{MerklRolles_Ward} which is a more general version of \Cref{l:ward} in the set-up of LERRW on a finite graph with initial edge weights $a_e$ (we have previously defined LERRW in the case $a_e\equiv a$, but the model can be defined for arbitrary positive initial weights in an identical fashion), and $\pi$ denotes the field of random conductances/stationary distribution as before.

\begin{lemma}
\label{l:merkl-rolles}
If $v$ is the starting point of the LERRW and $w$ is any other vertex
then 
\[
E_P\left[\sqrt{\frac{\pi(w)}{\pi(v)}}\right]=\frac{\Gamma((a_{w}+1)/2)\Gamma(a_{v}/2)}{\Gamma(a_{w}/2)\Gamma((a_{v}+1)/2)}
\]
where $a_{v}:=\sum_{e\sim v} a_{e}$ is the sum over all edges $e$ incident to $v$.
\end{lemma}

\begin{proof}
This is proved in Merkl and Rolles \cite{MerklRolles_Ward}, but since
it is not written completely explicitly, let us explain how to derive
this from their results. Merkl and Rolles fix one reference edge $e_{0}$
and normalize their weights such that the weight of $e_{0}$ is 1.
This, of course, does not change $\pi(v)/\pi(w)$ as the normalizing
constant is cancelled out. Formulas (9.1)-(9.2) in \cite{MerklRolles_Ward}
give an exact formula for the density $\phi_{v,a}$ of the measure
corresponding to the starting vertex $v$ and initial weights $a$
(with respect to the Lebesgue measure on all edges except $e_{0}$).
The density does depend on the starting vertex, but in a relatively
simple way. Directly from \cite[(9.1)-(9.2)]{MerklRolles_Ward} we
get 
\begin{equation}
\frac{\phi_{w,a}}{\phi_{v,a}}=\frac{\pi^{(a_{w}+1)/2}(w)\pi^{a_{v}/2}(v)}{\pi^{a_{w}/2}(w)\pi^{(a_{v}+1)/2}(v)}\frac{\Gamma(a_{w}/2)\Gamma((a_{v}+1)/2)}{\Gamma((a_{w}+1)/2)\Gamma(a_{v}/2)}=\gamma\sqrt{\frac{\pi(w)}{\pi(v)}},\label{eq:MR}
\end{equation}
where $\gamma$ is the ratio of products of $\Gamma$-s in the middle
term. Thus the quantity we need to calculate is
\[
E_P\left[\sqrt{\frac{\pi(w)}{\pi(v)}}\right]=\int\sqrt{\frac{\pi(w)}{\pi(v)}}\phi_{v,a}d\textrm{Leb}\stackrel{\textrm{(\ref{eq:MR})}}{=}\int\frac{1}{\gamma}\frac{\phi_{w,a}}{\phi_{v,a}}\phi_{v,a}d\textrm{Leb}=\frac{1}{\gamma}\int\phi_{w,a}d\text{Leb}=\frac{1}{\gamma}
\]
where the last equality follows because $\phi_{w,a}$ is the density
of some probability measure, so it integrates to the probability of
the entire space, namely 1 (the $d$Leb above is the Lebesgue measure
on all edges except $e_{0}$).
\end{proof}

The key estimate (this corresponds to \Cref{l:partition-function-tail-bound} in the one-dimensional case) is the following. 

\begin{lemma}
    \label{l:pi0}
    Let $d\ge 2$ and $\mathbb{T}_N^d$ be fixed. There exists $a_0=a_0(d)$ such that for all $a<a_0$ there exists $C=C(a)>0$, not depending on $N$, such that for all $y\ge 2$ we have, for the random field $\pi$ corresponding to starting point $0$,
    $$P(\pi(0)^{-1}\ge y) \le \frac{C (\log y)^{3d/2}}{y^{1/2}}.$$
\end{lemma}

\begin{proof}
    Since $\sum_{x\in \mathbb{T}_N^d} \pi(x)=1$ it follows that for $K>0$ 
    $$P(\pi(0)^{-1}\ge y) \le P\left(\sum_{x:\|x\|_{\infty}<K\log y} \frac{\pi(x)}{\pi(0)}\ge \frac{y}{2}\right)+P\left(\sum_{x:\|x\|_{\infty}\ge K\log y} \frac{\pi(x)}{\pi(0)}\ge \frac{y}{2}\right).$$
    By \cite[Theorem~2]{AngelEtAl_LocalizationLinearlyEdge_2014} we know that for $a<a_0$ we have for all $x\in \mathbb{T}_N^d$
    $$P\left(\frac{\pi(x)}{\pi(0)}\ge e^{-c\|x\|_{\infty}}\right)\le e^{-c\|x\|_{\infty}}$$
    for some $c>0$. Summing over all $x$ with $\|x\|_{\infty}>K\log y$ for some large but fixed $K$ this gives (as in the proof of \eqref{e:tailzlarge} and \Cref{l:local}) 
    $$P\left(\sum_{x:\|x\|_{\infty}\ge K\log y} \frac{\pi(x)}{\pi(0)}\ge \frac{y}{2}\right)\le y^{-3/4}.$$
    By \Cref{l:merkl-rolles}, a union bound and Markov's inequality, we have 

    \begin{align*}
      P\left(\sum_{x:\|x\|_{\infty}<K\log y} \frac{\pi(x)}{\pi(0)}\ge \frac{y}{2}\right)
      &\le  \sum_{x:\|x\|_{\infty}<K\log y} P\left(\frac{\pi(x)}{\pi(0)}\ge \frac{y}{2(4K\log y)^d} \right)\\
      &\le \sum_{x:\|x\|_{\infty}<K\log y} P\left(\sqrt{\frac{\pi(x)}{\pi(0)}}\ge \frac{y^{1/2}}{(2(4K\log y)^{d})^{1/2}} \right)\\
        &\le  (8K)^{3d/2} \frac{(\log y)^{3d/2}}{y^{1/2}}.
    \end{align*}
     The above two estimates combined complete the proof of the lemma.
\end{proof}

\begin{proof}[Proof of \Cref{l:hdtruncated}]
The proof of \Cref{l:hdtruncated} is identical to the proof of Proposition \ref{p:return-time-upper-bound} except every use of \Cref{l:partition-function-tail-bound} is replaced by \Cref{l:pi0}. We omit the details.  
\end{proof}

We conclude with a couple of remarks.

\begin{remark}
Our proof of \Cref{t:hd} essentially uses only the exponential localization of the (annealed) stationary measure (which holds for all finite graphs for small $a$ \cite{AngelEtAl_LocalizationLinearlyEdge_2014}), \Cref{l:merkl-rolles} (which also holds for all finite graphs) and the fact that $\mathbb Z^d$ has a polynomial growth so that we can take a union bound over all points in a ball of radius of order $\log n$ without losing anything in the exponent. Therefore, one expects that \Cref{t:hd} will remain valid for any vertex-transitive graph of polynomial growth for $a$ small enough depending on the degree.
\end{remark}
\begin{remark}
Wang and Zeng \cite[Theorem~1]{Wang_Zeng} have recently shown exponential decay, {at energy zero}, of small fractional moments of the Green's function for the $H^{2|2}$ model on $\mathbb{Z}^2$ for every constant edge weight $W>0$. The connection between $H^{2|2}$ and VRJP shows that the same result is true for VRJP as well, which in turn makes one speculate that the analogue of \cite[Theorem 2]{AngelEtAl_LocalizationLinearlyEdge_2014} holds for LERRW on $\mathbb{Z}^2$ for all $a>0$. This would then imply Theorem \ref{t:hd} for $\mathbb{Z}^2$ for all $a>0$.
\end{remark}

\backmatter

\bmhead{Acknowledgments}
RB thanks Allan Sly for useful discussions. Much of this work was done during GK's visit to ICTS during March 2026 for the program ``Geometric methods in percolation and spin models'' (ICTS/GPSM/2026/03) --- we acknowledge the support from ICTS.

RB, AD and PV were partially supported by the DAE project nos.\ RTI4013 and  RTI4019 via ICTS. RB also acknowledges the support from an endowment of the Infosys Foundation via the Infosys Random Geometry Centre of TIFR. AD acknowledges support from the J.C.~Bose Fellowship (JCB/2022/000014) of the Science and Engineering Research Board, Department of Science and Technology, Government of India. GK acknowledges support from the Israel Science Foundation and the Binational Science Foundation.

\bmhead{AI declaration} AI was used in this paper to locate references in the literature. It was also used to proofread an almost final version of the draft following which we made a few minor corrections.

\begingroup
\setlength{\bibsep}{9pt} % or \setlength{\itemsep}{0pt} for thebibliography
\bibliography{references}
\endgroup

% \bibliography{references}

\end{document}